\documentclass[a4paper,12pt,reqno]{amsart}

\usepackage{amsmath}
\usepackage{tikz-cd}
\usepackage{amscd}
\usepackage{amssymb}
\usepackage{mathrsfs}
\usepackage[left=2.5cm,right=2.5cm,bottom=3cm,top=3cm]{geometry}
\newtheorem{thm}{Theorem}[section]

\newtheorem{lem}[thm]{Lemma}

\newtheorem{prop}[thm]{Proposition}
\theoremstyle{definition}

\newtheorem{rem}[thm]{Remark}
\newtheorem{exmp}[thm]{Example}

\numberwithin{equation}{section}
\newcommand{\dd}{\sqrt{-1}\partial\bar{\partial}}

\begin{document}

\title[Compact K\"ahler manifolds with nonpositive HSC]{Compact K\"ahler manifolds with nonpositive holomorphic sectional curvature}

\author{Yashan Zhang}

\thanks{Partially supported by National Natural Science Foundation of China (No. 12371057) and Natural Science Foundation of Hunan Province (No. 2024JJ2006)}

\address{Hunan University, Changsha, China}
\email{yashanzh@hnu.edu.cn}

\begin{abstract}
In this paper, we prove that for an $n$-dimensional compact K\"ahler manifold $X$ of nonpositive holomorphic sectional curvature and intermediate numerical dimension $\nu$, its universal cover splits off a flat factor $\mathbb C^{n-\nu}$ and it has a finite unramified cover which is a holomorphic torus bundle over a $\nu$-dimensional compact K\"ahler manifold of ample canonical line bundle; in particular,  $X$ has a semi-ample canonical line bundle. 
\end{abstract}

\maketitle

\section{Introduction}
The relation between holomorphic sectional curvature and Ricci curvature is a basic question in complex differential geometry. For a K\"ahler metric, both holomorphic sectional curvature and Ricci curvature are dominated by bisectional curvature and dominate scalar curvature (see \cite[Remark 7.20]{Zhe00}). In general, when the complex dimension is at least two, for a \emph{fixed} K\"ahler metric, these two curvature notions do not have much direct relation in pointwise sense. Thanks to Yau's solution to Calabi conjecture \cite{Yau78}, negativity of Ricci curvature is deeply related to positivity of the canonical line bundle. According to conjectures of Yau, the negativity of the holomorphic sectional curvature should
closely affect the positivity of the canonical line bundle. Precisely, Yau conjectured that a
compact K\"ahler manifold of negative holomorphic sectional curvature has an ample canonical line bundle, which is equivalent to that if a
compact K\"ahler manifold admit a K\"ahler metric $\omega'$ of negative holomorphic sectional curvature, then it also admits a K\"ahler metric $\omega''$ (which may be different from $\omega'$) of negative Ricci curvature. This conjecture was solved in a breakthrough of Wu-Yau \cite{WY16} provided
that the manifold is projective, while the surface case and threefold case were previously proved by Wong \cite{W} and Heier-Lu-Wong \cite{HLW10}. Tosatti-Yang \cite{TY} extended Wu-Yau's work to the compact K\"ahler case and hence proved Yau's conjecture in full generality. Wu-Yau \cite{WY16b} and Diverio-Trapani \cite{DT} further proved that a compact K\"ahler manifold of quasi-negative holomorphic sectional curvature has ample canonical line bundle (also see \cite{WWY} for the
special case that the manifold has Picard number one and \cite{ZysZ} for a further extension to an almost quasi-negative holomorphic sectional curvature condition). \\

In this paper, we shall focus on the case of nonpositive holomorphic sectional curvature.
Let $X$ be an $n$-dimensional compact K\"ahler manifold of nonpositive holomorphic sectional curvature, $n\ge2$. In the solution to above-mentioned Yau's conjecture and its extension to quasi-negative case \cite{DT,TY,WY16,WY16b,ZysZ}, a key step is to first prove nefness of the canonical line bundle under nonpositive holomorphic sectional curvature condition. Thanks to Yau's Schwarz lemma \cite{Yau}, $X$ does not admit any rational curve, and then for projective $X$, we know the canonical line bundle $K_X$ must be nef by Mori's cone theorem. For the general compact K\"ahler $X$, we still have that $K_X$ is nef, thanks to a theorem of Tosatti-Yang \cite{TY} (also see \cite{Zys} for an extension). Motivated by Abundance Conjecture it is very natural to expect further that $K_X$ is semi-ample (see e.g. \cite{DT,HLW16,HLWZ,Zys}). This serves as a primary motivation for our study here.\\

This work is also strongly motivated by the study on a stronger curvature condition, namely,  nonpositive \emph{bisectional} curvature. According to another conjecture of Yau \cite[Conjecture in page 264]{WuZh} and its solution by Wu-Zheng \cite{WuZh} and Liu \cite{Liu} (also see \cite{Yau74,Zhe95,Zhe02} for earlier results), a compact K\"ahler manifold $X$ of nonpositive bisectional curvature has a finite unramified cover, which admits a holomorphic torus bundle over a compact K\"ahler manifold $N$ with nonpositive bisectional curvature, ample canonical line bundle and $dim \,N=kod(X)$ (see \cite[Theorem 1.10]{HLWZ} for a stronger version in projective case); in particular, $K_X$ is semi-ample. It is natural to wonder that does a similar structure theorem can be carried out under the nonpositive holomorphic sectional curvature. Actually, thanks to a theorem of Heier-Lu-Wong-Zheng \cite[Theorem 1.6]{HLWZ}, a projective manifold $X$ of nonpositive sectional curvature has a finite unramified cover $A\times N$, where $A$ is a projective complex torus and $N$ is a projective manifold of nonpositive holomorphic sectional curvature with $dim\, N=n(X)$, here $n(X)$ is the \emph{nef dimension} of $X$ defined in \cite[Theorem 2.4]{HLW16}. We may mention that in general $n(X)\ge \nu(X)\ge kod(X)$, and the equalities hold if $K_X$ is semi-ample; further, ampleness of $K_N$ in unclear. Therefore, semi-ampleness of $K_X$ does not follow from \cite[Theorem 1.6]{HLWZ}. Actually, semi-ampleness of $K_X$ in the projective case is formulated as a conjecture in \cite[Conjecture 1.11 and Remark 2.3]{HLWZ} (also see \cite[Question 1.3]{DT} and \cite[Conjecture 4.3]{HLW16}).\\

In this paper, we shall prove a structure theorem and semi-ampleness of canonical line bundle for a compact K\"ahler manifold of nonpositive holomorphic sectional curvature. 
\begin{thm}\label{thm-main}
Let $(X,\omega)$ be an $n$-dimensional compact K\"ahler manifold of nonpositive holomorphic sectional curvature, and the numerical dimension $\nu$ of $X$ satisfies $1\le \nu\le n-1$.
\begin{itemize}
\item[(1)] The universal cover of $(X,\omega)$ is holomorphically isometric to 
$$(\mathbb C^{n-\nu},\omega_E)\times(Y,\omega_Y),$$ 
where $(Y,\omega_Y)$ is a $\nu$-dimensional complete K\"ahler manifold of nonpositive holomorphic sectional curvature;
\item[(2)] There exists a finite unramified cover $Z$ of $X$ and a holomorphic and metric torus bundle $f:Z\to B$ satisfying that $B$ has an ample canonical line bundle $K_B$ and $K_Z=f^*K_B$;
\item[(3)] $K_X$ is semi-ample.
\end{itemize}
\end{thm}

The above theorem does not contain the extremal numerical dimension cases $\nu=0$ and $\nu=n$, which were already well understood in previous works \cite{WY16b,DT,HLW16}.

\begin{rem}
As a consequence of item (1) in Theorem \ref{thm-main}, on a compact K\"ahler manifold of nef canonical line bundle and numerical dimension one, if a K\"ahler metric $\omega$ has nonpositive holomorphic sectional curvature, then it has nonpositive bisectional curvature, too. In general, this fails when numerical dimension is at least two, see Examples \ref{ex-curv} and \ref{ex-curv-1} in Appendix \ref{app-ex}.
\end{rem}

\begin{rem}
Combining the semi-ampleness of $K_X$ given by Theorem \ref{thm-main} and Heier-Lu-Wong-Zheng's work in projective case \cite[Theorem 1.6]{HLWZ}, we conclude that a \emph{projective} manifold $X$ of nonpositive holomorphic sectional curvature has a finite unramified cover $A\times N$, where $A$ is a projective complex torus and $N$ is a projective manifold of nonpositive holomorphic sectional curvature with $K_N$ being ample and $dim\, N=kod(X)$.
\end{rem}

\subsection*{Proof idea and organization} Our proof roughly follows Wu-Zheng's strategy \cite{WuZh} but with substantial differences. Let's firstly summarize Wu-Zheng's proof in nonpositive bisectional curvature case \cite{WuZh} (also see \cite{Zhe02,Liu}) as two main steps: the step 1 is to identify the flat Euclidean factor in the universal cover by studying the foliation defined by kernel of Ricci curvature, which is crucially based on a basic fact that if a compact K\"ahler manifold $(M,\omega)$ has nonpositive bisectional curvature, then the Ricci curvature of $\omega$ is also nonpositive everywhere and in its kernel direction $v$ one has $R^\omega(v,\cdot,\cdot,\cdot)=0$. Then Wu-Zheng proved that over the open subset $U$ where the Ricci curvature has its maximal rank $r$, its kernel defines a holomorphic foliation by complete flat totally geodesic complex submanifolds, and hence there is a local splitting with $(n-r)$-dimensional flat Euclidean factor \cite[Theorems A and B, Corollary C]{WuZh}. To obtain a global splitting, Wu-Zheng applied the additional real-analyticity assumption on the metric, while Liu \cite{Liu} proved that, without additional assumptions on the metric, the Ricci curvature actually has constant rank by using a K\"ahler-Ricci flow method. Therefore, $(M,\omega)$ has a global holomorphic universal cover $(\mathbb C^{n-r},\omega_E)\times (N,\omega_N)$, where $\omega_N$ has nonpositive bisectional curvature and \emph{quasi-negative Ricci curvature}. In step 2, basing on the universal cover structure and the quasi-negativity of Ricci curvature of the non-Euclidean factor, Wu-Zheng developed a finite-cover method to conclude a finite unramified cover which is a holomorphic torus bundle over a compact K\"ahler manifold of ample canonical line bundle \cite[Theorem E]{WuZh} (also see Theorem \ref{thm-wz-1} in Section \ref{sect-proof} for a precise statement). This finishes their proof of the main structure theorems in \cite{WuZh} and \cite{Liu}.

To carry out Wu-Zheng's strategy in our nonpositive \emph{holomorphic sectional} curvature case, we need substantial modifications in both steps 1 and 2. Let $(X,\omega)$ be an $n$-dimensional compact K\"ahler manifold of nonpositive holomorphic sectional curvature and numerical dimension $\nu\in[1,n-1]$. The step 1 is again to obtain a flat Euclidean factor of dimension $(n-\nu)$ in the universal cover of $(X,\omega)$. However, since $\omega$ is only assumed to have nonpositive holomorphic sectional curvature, in general the Ricci curvature of $\omega$ is no longer nonpositive (see Examples \ref{ex-curv} and \ref{ex-curv-1} in Appendix \ref{app-ex}) and the kernel of Ricci curvature no longer coincides with the kernel of curvature tensor. Consequently, it seems Wu-Zheng's Ricci kernel foliation method can not be applied in our case. Instead, we shall construct a parallel rank-$(n-\nu)$ projection of $T^{1,0}X$ by studying degeneration of endomorphisms along Wu-Yau's continuity equation \cite{WY16}. More precisely, let $\omega_t$ be the family of K\"ahler metrics solving
$$Ric(\omega_t)=-\omega_t+t\omega,\,\,\,\,t\in(0,1],$$
and denote the associated Riemannian metrics of $\omega$ and $\omega_t$ by $g$ and $\tilde g=\tilde g_t$, respectively. In Section \ref{sect-proj} we shall prove that the endomorphisms $A(t):=t\tilde g^{-1}g$ subsequently weakly converge to a smooth parallel rank-$(n-\nu)$ projection, whose image $E$ is a flat parallel  rank-$(n-\nu)$ holomorphic subbundle of $T^{1,0}X$, see Proposition \ref{prop-A-conv}. Then the universal cover is holomorphically isometric to $(\mathbb C^{n-\nu},\omega_E)\times (Y,\omega_Y)$, where $\omega_Y$ has nonpositive holomorphic sectional curvature, see Proposition \ref{prop-derham} is Section \ref{sect-split}. This finishes the step 1. To carry out Wu-Zheng's step 2, we encounter the difficulty that, except $\nu=1$, quasi-negativity of Ricci curvature of the non-Euclidean factor $(Y,\omega_Y)$ is unclear (while in nonpositive bisectional curvature case with the splitting constructed from Ricci kernel foliation, the non-Euclidean factor $(N,\omega_N)$ automatically has quasi-negative Ricci curvature, see \cite{WuZh,Liu}), which prevents us from directly applying Wu-Zheng's finite-cover argument in \cite[Theorem E, Claims 1 and 2]{WuZh} to finish the step 2. The key observation in our case is that the universal cover of $(X,\omega_t)$ also splits with respect to the same universal cover map, and is holomorphically isometric to $(\mathbb C^{n-\nu},t\omega_E)\times (Y,\eta_t)$, where, importantly, $\eta_t$ can be proved to have negative Ricci curvature on $Y$ for sufficiently small $t$, see Propositions \ref{prop-split-omega-t} and \ref{prop-eta-ricci} in Section \ref{sect-split}. Then, in Section \ref{sect-proof}, up to a rescaling  we use $\omega_t$ and the corresponding $\eta_t$ as auxiliary metrics to apply Wu-Zheng's finite-cover argument in \cite[Theorem E, Claims 1 and 2]{WuZh} to finish the step 2. After establishing the structure theorem, semi-ampleness of $K_X$ can be easily checked, see Lemma \ref{lem-semiample} and subsection \ref{subsect-poof} in Section \ref{sect-proof}.

\section{Endomorphisms along Wu-Yau continuity equation}\label{sect-proj}

Consider Wu-Yau continuity equation of $\varphi_t$ \cite{WY16}:
\begin{equation}\label{eq-wy}
(t\omega-Ric(\omega)+\dd\varphi_t)^n=e^{\varphi_t}\omega^n.
\end{equation}
Since $K_X$ is nef by Tosatti-Yang \cite{TY}, by Yau's theorem \cite{Yau78}, \eqref{eq-wy} has a smooth solution $\varphi_t$ for $t>0$, and $\omega_t:=t\omega-Ric(\omega)+\dd\varphi_t$, $t\in(0,1]$, is a family of K\"ahler metrics satisfying
\begin{equation}\label{eq-wy-ric}
Ric(\omega_t)=-\omega_t+t\omega.
\end{equation}
We firstly collect necessary estimates along the continuity equation \eqref{eq-wy}.
\begin{lem}\label{lem-est}
Let $\varphi_t$ and $\omega_t$ be as above, $t\in(0,1]$, and set
$$V(t):=V_{\omega_t}:=\int_X\omega_t^n, \,\,\,f_t:=\frac{\omega_t^n/V(t)}{\omega^n/V_\omega}.$$
There is a uniform positive constant $C$, depending only on $\omega$ and $n$, such that the followings hold uniformly for $t\in(0,1]$.
\begin{itemize}
\item[(1)] $V(t)=t^{n-\nu}b(t)$, where $b$ is a polynomial and $b(0)>0$;
\item[(2)] $\int_X(\varphi_t-\sup_X\varphi_t)\frac{\omega^n}{V_\omega}\ge-C$;
\item[(3)] $e^{\varphi_t-\sup_X\varphi_t}\le f_t\le e^C$;
\item[(4)] Let $w$ be a smooth function on $X$ with $\Delta_{\omega_t}w\ge-1$ on $X$, then
$$w-\int_{X}w\frac{\omega_t^n}{V(t)}\le C.$$
\end{itemize}
\end{lem}
The proof of items (2) and (4) will involve Green's function, which we recall here: for a K\"ahler metric $\chi$ on $X$, its Green's function $G_{\chi}$ is defined by 
$$\Delta_{\chi} G_{\chi}(x,\cdot)=-\delta_x(\cdot)+V_{\chi}^{-1}\,\,\,\mathrm{and}\,\,\,\int_XG_{\chi}(x,\cdot) \chi^n=0.$$ 
\begin{proof}
Item (1) follows from definition of numerical dimension $\nu$ of $X$. For item (2), firstly note that one can fix a sufficiently large number $K$ with $\varphi_t-\sup_X\varphi_t\in PSH(X,K\omega)$, $t\in(0,1]$, implying $\Delta_\omega(\varphi_t-\sup_X\varphi_t)\ge-nK$. Then applying Green formula to $\varphi_t-\sup_X\varphi_t$ at its maximal value point $x_t$ with $(\varphi_t-\sup_X\varphi_t)(x_t)=0$ gives
$$-\int_X(\varphi_t-\sup_X\varphi_t)\frac{\omega^n}{V_\omega}=-\int_XV_\omega G_\omega(x,\cdot)(\Delta_\omega(\varphi_t-\sup_X\varphi_t)+nK)\frac{\omega^n}{V_\omega}\le nKC_0,$$
where $-C_0$ is a lower bound of $V_\omega G_\omega$ on $X\times X$.  

To see item (3), simply note that, by defining equation of $\varphi_t$,
$$f_t=\frac{e^{\varphi_t-\sup_X\varphi_t}}{\int_Xe^{\varphi_t-\sup_X\varphi_t}\frac{\omega^n}{V_\omega}},$$
while
$$e^{-C}\le e^{\int_X(\varphi_t-\sup_X\varphi_t)\frac{\omega^n}{V_\omega}}\le \int_Xe^{\varphi_t-\sup_X\varphi_t}\frac{\omega^n}{V_\omega}\le 1.$$
Finally we prove item (4). Combining uniform diameter bound for $(X,\omega_t)$ proved in \cite{FGS} and automatic uniform Ricci lower bound $Ric(\omega_t)\ge-\omega_t$, we conclude from Cheng-Li's classical result \cite{CL} (also see \cite{BM}) that there is a positive number $C_1$ with $V_{\omega_t}G_{\omega_t}(x,y)\ge-C_1$, $\forall x,y\in X,\,t\in(0,1]$. Now applying Green formula with repsect to $\omega_t$ gives item (4). We mention that estimates in this lemma do not involve nonpositive holomorphic sectional curvature.
\end{proof}

Denote the associated Riemannian metrics of $\omega$ and $\omega_t$ by $g$ and $\tilde g$, respectively. Define a family of endomorphisms of $T^{1,0}X$ by
$$A=A_t:=t\tilde g^{-1}g.$$
Locally in a holomorphic chart, write $\tilde g=(\tilde g_{i\bar j})$ and $g=(g_{i\bar j})$, then $A=(A^i_{\,\,j})$ with $A^i_{\,\,j}=t\tilde g^{\bar ki}g_{j\bar k}$. It is easy to see from the definition that $\tilde g(Au,\bar v)=tg(u,\bar v)$ and hence $A$ is self-adjoint and positive definite with respect to both $\tilde g$ and $g$. 

Our main goal in this section is to obtain compactness of $A=A_t$ in $L^1(X,\frac{\omega^n}{V_\omega})$ as $t\to0$, by developing a $W^{1,1}$ bound for $A$ with respect to the fix metric $g$. A simple observation is the following $L^1$ bound for $A$.
\begin{lem}\label{lem-L1}
Along the continuity equation \eqref{eq-wy-ric}, we have
$$|A|_g\le n\,\,\,\,on\,\,\,\,X,\,\,\,\,\,\,and\,\,\,\,\,\,\int_X|A|_g\frac{\omega^n}{V_\omega}\le n.$$
\end{lem}
\begin{proof}
Actually, as proved in \cite{WY16,TY}, we have pointwise bound $tr A=t\cdot tr_{\omega_t}\omega\le n$ on $X$, which implies $|A|^2_g\le(tr A)^2\le n^2$ on $X$ and hence $\int_X|A|_g\frac{\omega^n}{V_\omega}\le n$. 
\end{proof}

Next we shall derive an $L^1$ bound for $|\nabla^gA|_g$, which can be reduced to an $L^1$ bound of $\mathcal E$ by the following lemma.
\begin{lem}\label{lem-nabla-bd}
Along the continuity equation \eqref{eq-wy-ric}, set 
$$D:=\nabla^g-\nabla^{\tilde g},\,\,\,\,\, \mathcal E:=t|D|^2_{\tilde g^*\otimes \tilde g^*\otimes g},$$
where we regard $D$ as a section of $\Omega^{1,0}X\otimes\Omega^{1,0}X\otimes T^{1,0}X$ and $\Omega^{1,0}X$ is equipped with the metric $\tilde g^*$ induced by $\tilde g$. There is a uniform positive number $C$ such that for $t\in(0,1]$,
$$\int_X|\nabla^gA|_g\frac{\omega_t^n}{V(t)}\le C\left(\int_X\mathcal E\frac{\omega_t^n}{V(t)}\right)^{\frac12}.$$
\end{lem}
\begin{proof}
For $x\in X$, fix a $g$-normal holomorphic coordiates $\{z^i\}$ centered at $x$ with $A$ being diagonalized at $x$, namely, setting $e_i:=\partial_i|_x:=\frac{\partial}{\partial z^i}|_x$, there hold $Ae_i=a_ie_i$ at $x$, $a_i$'s are positive eigenvalues of $A$. Then, by direct computations and definition of $D$, 
\begin{align}
(\nabla^g_iA)^k_{\,\,j}=-\tilde g^{\bar lk}(\partial_i\tilde g_{s\bar l})A^s_{\,\,j}=-\Gamma(\tilde g)_{is}^kA^s_{\,\,j}=a_jD_{ij}^k.\nonumber
\end{align}
Moreover, using $g$-self-adjointness of $A$, for any $(1,0)$-vector $Y$ there holds $\nabla^g_{\bar Y}A=(\nabla^g_YA)^{*_{g}}$, which is the adjoint of $\nabla^g_YA$ with respect to $g$, and hence 
\begin{align}
(\nabla^g_{\bar i}A)^k_{\,\,j}=a_k\overline{D_{ik}^j}.\nonumber
\end{align}
In conclusion,
$$|\nabla^gA|_g^2=2\sum_{i,j,k=1}^na_j^2|D_{ij}^k|^2.$$
On the other hand, in the coordinates chosen above, $\tilde g_{i\bar j}=\frac{t}{a_i}\delta_{ij}$ at $x$, and then
$$\mathcal E=t\sum_{i,j,k=1}^n\frac{a_ia_j}{t^2}|D_{ij}^k|^2=\sum_{i,j,k=1}^n\frac{a_ia_j}{t}|D_{ij}^k|^2.$$
Therefore,
\begin{align}
|\nabla^gA|_g^2&=2\sum_{i,j,k}\frac{ta_j^2}{a_ia_j}\cdot\frac{a_ia_j}{t}|D_{ij}^k|^2=2\sum_{i,j,k}a_j\frac{t}{a_i}\frac{a_ia_j}{t}|D_{ij}^k|^2\nonumber\\
&\le2\sum_{i,j,k}\left(\sum_pa_p\right)\left(\sum_q\frac{t}{a_q}\right)\frac{a_ia_j}{t}|D_{ij}^k|^2=2 \,trA\cdot tr_g\tilde g\sum_{i,j,k}\frac{a_ia_j}{t}|D_{ij}^k|^2\le2n(tr_g\tilde g)\mathcal E.\nonumber
\end{align}
We now apply Cauchy-Schwarz inequality to see 
\begin{align}
\int_X|\nabla^gA|_g\frac{\omega_t^n}{V(t)}\le \sqrt{2n}\left(\int_Xtr_g\tilde g\frac{\omega_t^n}{V(t)}\right)^{\frac12}\left(\int_X\mathcal E\frac{\omega_t^n}{V(t)}\right)^{\frac12}\le C\left(\int_X\mathcal E\frac{\omega_t^n}{V(t)}\right)^{\frac12},\nonumber
\end{align}
where in the last inequality we have used Lemma \ref{lem-est} (3) to bound
$$\int_Xtr_g\tilde g\frac{\omega_t^n}{V(t)}\le C_1\int_Xtr_g\tilde g\frac{\omega^n}{V_\omega}=\frac{nC_1}{V_\omega}\int_X\omega_t\wedge\omega^{n-1}\le C.$$
\end{proof}

Given Lemma \ref{lem-nabla-bd}, to obtain an $L^1$ bound for $|\nabla^gA|_g$, we are natural to bound the integral $\int_X\mathcal E\frac{\omega_t^n}{V(t)}$, to which end we shall need some more preparations. 

We first extract a useful term in Chern-Lu formula, which will play an important role in the remaining discussions. In general, for a $g$-self-adjoint endomorphism $B=(B^i_{\,\,j})$, define a smooth function on $X$:
$$Q_g(B):=R^g_{i\bar jk\bar l}B^i_{\,\,\alpha}B^k_{\,\,\beta}g^{\bar j\alpha}g^{\bar l\beta}.$$
Given a point $x\in X$, we may fix a $g$-unitary frame $\{e_i\}$ of $T^{1,0}X$ around $x$ with $B$ being diagonalized at $x$, namely, $Be_i=a_ie_i$, $i=1,...,n,$, where $a_i$'s are eigenvalues of $B$. Then
\begin{equation}\label{eq-Q}
Q_g(B)=\sum_{i,j=1}^na_ia_jR^g(e_i,\bar e_i,e_j,\bar e_j).
\end{equation}

\begin{lem}[Royden's trick]\label{lem-royden}
Let $B$ be a $g$-self-adjoint and $g$-semi-positive definite endomorphism of $T^{1,0}X$ and $Q_g(B)$ defined as above. Then $Q_g(B)\le0$ on $X$, and $Q_g(B)=0$ at $x$ implies that for any eigenvector $v$ of $B$ at $x$ with positive eigenvalue, $R^g(v,\bar v,v,\bar v)=0$.
\end{lem}
\begin{proof}
Arbitrarily fix $x\in X$. Choose a $g$-unitary basis $\{e_i\}$ of $T^{1,0}_xX$ such that $e_i$ is eigenvector of $A$ with $Ae_i=a_ie_i$, $a_i\ge0$. Assume there are $d$ positive eigenvalues $a_1,...,a_d$. Let $\xi_i:=\sqrt{a_i}e_i$ and for $\tau=(\tau_1,...,\tau_d)\in\{1,-1,\sqrt{-1},-\sqrt{-1}\}^d$,  $\xi_\tau:=\sum_{i=1}^d\tau_i\xi_i$, then  
\begin{align}
2Q_g(B)(x)&=2\sum_{i,j=1}^nR^g(\xi_i,\bar\xi_i,\xi_j,\bar\xi_j)\nonumber\\
&=\frac{1}{4^d}\sum_{\tau\in\{1,-1,\sqrt{-1},-\sqrt{-1}\}^d}R^g(\xi_\tau,\bar\xi_\tau,\xi_\tau,\bar\xi_\tau)+\sum_{i=1}^dR^g(\xi_i,\bar\xi_i,\xi_i,\bar\xi_i),
\end{align}
where in the last equality we have used Royden's trick in \cite[page 552]{R}.
Since $g$ has nonpositive holomorphic sectional curvature, we have proved Lemma \ref{lem-royden}.
\end{proof}

\begin{lem}[Chern-Lu formula]\label{lem-chern-lu}
Along the continuity equation \eqref{eq-wy-ric}, set 
$T:=tr A=t\cdot tr_{\omega_t}\omega$. There holds
$$\Delta_{\omega_t} T=\mathcal E+tr(A^2)-T-t^{-1}Q_g(A).$$
\end{lem}
\begin{proof}
This is exactly the Chern-Lu formula (see e.g. \cite[(3.5)]{WY16}), up to multiplying the factor $t$. For completeness we present a proof here. Fix $x\in X$. Choose $\tilde g$-normal holomorphic coordinates $(z^i)$ centered at $x$ with diagonalized $g$ at $x$. For $v_i=\frac{\partial}{\partial z^i}|_x$, we have
$\tilde g_{i\bar j}=\tilde g(v_i,\bar v_j)=\delta_{ij}$ and $g_{i\bar j}=g(v_i,\bar v_j)=\lambda_i\delta_{ij}$, and hence $Av_i=t\lambda_i v_i$ by the definition of $A$. Rescaling the $v_i$'s
gives the $g$-unitary eigenbasis used in the formula \eqref{eq-Q}. Therefore, we have
$$
  a_i=t\lambda_i,\,\,\, e_i=\frac{v_i}{\sqrt{\lambda_i}},\,\,\, T=\sum_i a_i,\,\,\, tr(A^2)=\sum_i a_i^2, \,\,\,t^{-1}Q_g(A)=t\sum_{i,j}R^g(v_i,\bar v_i,v_j,\bar v_j).$$
Moreover, writing $D_{v_i}v_j=D_{ij}^kv_k$ in the coordinates chosen above, we see that $D_{ij}^k=\Gamma(g)_{ij}^k=g^{\bar lk}\frac{\partial g_{j\bar l}}{\partial z^i}=\lambda_k^{-1}\frac{\partial g_{j\bar k}}{\partial z^i}$ at $x$. Therefore,
\begin{equation}\label{eq-E-normal-tilde-g}
\mathcal E=t\sum_{i,j,k}\lambda_k|D_{ij}^k|^2=t\sum_{i,j,k}\frac{1}{\lambda_k}\left|\frac{\partial g_{j\bar k}}{\partial z^i}\right|^2.
\end{equation}
In conclusion, 
\begin{align}
\mathcal E+tr(A^2)-T-t^{-1}Q_g(A)&=t\left(\sum_{i,j,k}\frac{1}{\lambda_k}\left|\frac{\partial g_{j\bar k}}{\partial z^i}\right|^2+\sum_{i}\lambda_i(t\lambda_i-1)-\sum_{i,j}R^g(v_i,\bar v_i,v_j,\bar v_j)\right)\nonumber\\
&=t\left(\sum_{i,j,k}\frac{1}{\lambda_k}\left|\frac{\partial g_{j\bar k}}{\partial z^i}\right|^2+\sum_{i}\lambda_iRic(\tilde g)_{i\bar i}-\sum_{i,j}R^g(v_i,\bar v_i,v_j,\bar v_j)\right)\nonumber,
\end{align}
where in the last equality we have applied the continuity equation to see that $Ric(\tilde g)_{i\bar j}=(t\lambda_i-1)\delta_{ij}$. Now the required formula is equivalent to
$$\Delta_{\omega_t}tr_{\omega_t}\omega=\sum_{i,j,k}\frac{1}{\lambda_k}\left|\frac{\partial g_{j\bar k}}{\partial z^i}\right|^2+\sum_{i}\lambda_iRic(\tilde g)_{i\bar i}-\sum_{i,j}R^g(v_i,\bar v_i,v_j,\bar v_j),$$
which is exactly the classical Chern-Lu formula.

Lemma \ref{lem-chern-lu} is proved.
\end{proof}

We are now ready to prove the following key observations, including the desired bound for $\int_X\mathcal E\frac{\omega_t^n}{V(t)}$.

\begin{lem}\label{lem-int-conv}
Along the continuity equation \eqref{eq-wy-ric}, as $t\to0$, there hold
$$\int_X\sigma_k(A)\frac{\omega_t^n}{V(t)}=\binom{n-\nu}{k}+O(t),\,\,\,\,\int_X\mathcal E\frac{\omega_t^n}{V(t)}=O(t),\,\,\,\,-\int_XQ_g(A)\frac{\omega_t^n}{V(t)}=O(t^2),$$
where $\sigma_k$ is the $k$-th elementary symmetric polynomial, $1\le k\le n$.
\end{lem}
\begin{proof}
At a point $x\in X$, choose a $\tilde g$-unitary basis of eigenvectors of $A=t \tilde g^{-1}g$,
with eigenvalues $a_1,\ldots,a_n$. In this basis $t g$ has matrix
$diag(a_1,\ldots,a_n)$, since $\tilde g(Au,\bar v)=t g(u,\bar v)$. Then
$$
 \frac{(\omega_t+s t \omega)^n}{\omega_t^n}
  =\prod_{i=1}^n(1+s a_i)
  =\sum_{k=0}^n s^k \sigma_k(A),\qquad
 \sigma_k(A)=\sum_{1\le i_1<\cdots<i_k\le n} a_{i_1}\cdots a_{i_k}.
$$
Integrating the
polynomial with respect to $\frac{\omega_t^n}{V(t)}$ and using $[\omega_t]=2\pi c_1(K_X)+t[\omega]\) gives
\begin{align}\label{eq-expand}
 \sum_{k=0}^ns^k\int_X\sigma_k(A)\frac{\omega_t^n}{V(t)} 
  &=\int_X\frac{(\omega_t+s t \omega)^n}{V(t)}
  =\frac{V(t+s t)}{V(t)}\\
  &=(1+s)^{n-\nu}\frac{b(t+st)}{b(t)}=(1+s)^{n-\nu}\sum_{r=0}^{\nu}\frac{t^r b^{(r)}(t)}{r!\,b(t)}s^r\nonumber,
\end{align}
where in the last equality we have substituted $V(t)=t^{n-\nu} b(t)$ and then applied Tayler expansion on the $\nu$-degree polynomial $b(t+st)$ in $s$ at $s=0$.
This calculation holds for $s$ near zero and hence as an identity of polynomials in $s$. Since the coefficient of $s^{k-r}$ in $(1+s)^{n-\nu}$ is $\binom{n-\nu}{k-r}$, with
value zero if $k-r\notin\{0,\ldots,n-\nu\}$, multiplying the polynomials and then comparing both sides gives,
$$
 \int_X\sigma_k(A)\frac{\omega_t^n}{V(t)} 
 =\binom{n-\nu}{k}+
   \sum_{r=1}^{\min(k,\nu)}\binom {n-\nu}{k-r}\frac{t^r b^{(r)}(t)}{r!\,b(t)}
 =\binom{n-\nu}{k}+O(t),
$$
in the last equality we have used that $b(0)>0$ and each $b^{(l)}(t)$ is uniformly bounded for $t\in[0,1]$, $l=0,...,\nu$. This prove the first conclusion in this lemma.

To preceed, we also apply Tayler expansion to $V(t+st)$ in the right hand side of \eqref{eq-expand} at $s=0$ to see that, for $1\le k\le n$,
$$
 \int_X\sigma_k(A)\frac{\omega_t^n}{V(t)} 
 =\frac{t^k V^{(k)}(t)}{k!\,V(t)}.
$$
The cases $k=1$ and $k=2$ give 
\begin{equation}\label{eq-mt}m_t:=\int_XT\frac{\omega_t^n}{V(t)}=\int_X\sigma_1(A)\frac{\omega_t^n}{V(t)}=t\frac{V'(t)}{V(t)},\,\,\,\,\,\,\,\,\,\,\,2\int_X\sigma_2(A)\frac{\omega_t^n}{V(t)}=t^2\frac{V''(t)}{V(t)}.
\end{equation}
Note that elementarily there holds 
$$\int_X(T-m_t)^2\frac{\omega_t^n}{V(t)}=\int_X T^2\frac{\omega_t^n}{V(t)}-2m_t\int_X T\frac{\omega_t^n}{V(t)}+m_t^2
=\int_XT^2\frac{\omega_t^n}{V(t)}-m_t^2.$$
Moreover, using the chosen normal coordinates, we have $T=\sum_{i=1}^na_i$ and hence 
$$T^2=\sum_i a_i^2+2\sum_{i<j}a_i a_j
=tr(A^2)+2\sigma_2(A).$$ 
Now by integrating Chern-Lu formula in Lemma \ref{lem-chern-lu} and then applying the above two equalities to rearrange the terms, we arrive at

\begin{equation}\label{eq-E}
 \int_X\mathcal E\frac{\omega_t^n}{V(t)}-t^{-1}\int_XQ_g(A)\frac{\omega_t^n}{V(t)}+
       \int_X(T-m_t)^2\frac{\omega_t^n}{V(t)}
       =m_t-m_t^2+2\int_X\sigma_2(A)\frac{\omega_t^n}{V(t)}.
\end{equation}
To estimate the right hand side, we observe that
 \begin{align}
 m_t+2\int_X\sigma_2(A)\frac{\omega_t^n}{V(t)}-m_t^2&=\frac{tV'}{V}+\frac{t^2 V''}{V}-\frac{t^2(V')^2}{V^2}=t\frac{d}{d t}\left(\frac{tV'(t)}{V(t)}\right)\nonumber\\
 &=t(\log b)'(t)+t^2(\log b)''(t)=O(t)\nonumber.
 \end{align}
Each of the three terms on the left hand side of \eqref{eq-E} is nonnegative and hence is bounded by $Ct$. Consequently, the second and third conclusions in this lemma follow.

Lemma \ref{lem-int-conv} is proved.
\end{proof}

Combining Lemma \ref{lem-nabla-bd} and \ref{lem-int-conv} gives a decay estimate 
$$\int_X|\nabla^gA|_g\frac{\omega_t^n}{V(t)}=O(t^{\frac12}).$$
To apply compactness theorem, we need a uniform $L^1$ bound for $|\nabla^gA|_g$ with respect to a fixed volume density, say, $\frac{\omega^n}{V_\omega}$. Note that $\frac{\omega_t^n}{V(t)}=f_t\frac{\omega^n}{V_\omega}$, then it suffices to check a uniform positive lower bound for $f_t$, which is achieved as follows.

\begin{lem}\label{prop-f-lower}
There is a constant $C\ge1$ such that
$$f_t(x)\ge C^{-1},\,\,\,\,\, \forall\, x\in X,\,\,\, t\in(0,1].$$
\end{lem} 
\begin{proof}
The potential $\varphi_t$ in \eqref{eq-wy} depends smoothly on $t>0$. Differentiating the continuity equation \eqref{eq-wy} in $t$ gives
$$
 \dot\omega_t=\omega+\dd\dot \varphi_t,\qquad
 \dot \varphi_t=tr_{\omega_t} \omega+\Delta_{\omega_t}\dot \varphi_t .
$$
By definitions,
\begin{equation}\label{eq-Delta-w}
 f_t=\frac{e^{\varphi_t}\int_X\omega^n}{V(t)},\qquad
 w=w_t:=t\,\partial_t\log f_t=t\dot \varphi_t-m_t,
\end{equation}
where $m_t$ is defined in \eqref{eq-mt}. Thus \(\int_Xw\frac{\omega_t^n}{V(t)}=t\int_X\partial_t f_t\frac{\omega^n}{V_\omega}=0\).
Since \(t\) and \(m_t\) are spatial constants,
\begin{equation}\label{eq-delta-w}
 (1-\Delta_{\omega_t})w=t(\dot \varphi_t-\Delta_{\omega_t}\dot \varphi_t)-m_t=T-m_t.
\end{equation}
Applying the maximum principle on $w$, we have $\|w\|_{L^\infty(X)}\le\|T-m_t\|_{L^\infty(X)}\le n$, as both $T,\,m_t\in(0,n]$. Multiplying the equation \eqref{eq-delta-w} by $w$ and then integrating over $X$ gives
$$
 \int_X(w^2+|\partial w|_{\omega_t}^2)\frac{\omega_t^n}{V_t}
  =\int_X w(T-m_t)\frac{\omega_t^n}{V_t}
  \le \left(\int_Xw^2\frac{\omega_t^n}{V_t}\right)^{\frac12}\left(\int_X(T-m_t)^2\frac{\omega_t^n}{V_t}\right)^{\frac12}\le C\sqrt{t}\left(\int_Xw^2\frac{\omega_t}{V_t}\right)^{\frac12},
$$
where in the last inequality we have used $\int_X(T-m_t)^2\frac{\omega_t^n}{V_t}=O(t)$ by \eqref{eq-E}. Therefore, 
$$\int_Xw^2\frac{\omega_t}{V_t}\le Ct.$$

Next we shall derive a uniform gradient bound for $w$. Set $S:=|\partial w|_{\omega_t}^2=\tilde g^{\bar j i}w_i\overline{w_j}\), where subscripts
denote partial derivatives. Given a point $x\in X$, fix a $\tilde g$-normal coordinate centered at $x$, by a standard Bochner formula computation we have
$$
 \Delta_{\omega_t} S=\sum_{i,j}Ric(\omega_t)_{j\bar i}w_i\overline{w_j}
    +\sum_{i,p}\bigl(|w_{ip}|^2+|w_{i\bar p}|^2\bigr)
    +2Re\langle\partial\Delta_{\omega_t} w,\partial w\rangle_{\omega_t}.
 $$

Further, using Ricci lower bound for $\omega_t$ and 
$\Delta_{\omega_t} w=w-T+m_t$, we see
$$
 \Delta_{\omega_t} S\ge -S+2S-2Re\langle\partial T,\partial w\rangle_{\omega_t}
 \ge S-2|\partial T|_{\omega_t}\sqrt S
     \ge\frac12 S-2|\partial T|_{\omega_t}^2\ge\frac12 S-2n\mathcal E,
$$
where in the last inequality we have used the classical inequality $|\partial T|_{\omega_t}^2\le T\mathcal E$, as can be checked in the above chosen coordinates using formula of $\mathcal E$ in \eqref{eq-E-normal-tilde-g} and Cauchy-Schwarz inequality. Now consider a smooth function $H=S+2nT$ on $X$ and recall from Chern-Lu formula in Lemma \ref{lem-chern-lu},
$$\Delta_{\omega_t}T=\mathcal E+tr(A_t^2)-T-t^{-1}Q_h(A_t)\ge\mathcal E-T,$$
we have
$$\Delta_{\omega_t}H\ge\tfrac12 S-2n\mathcal E+2n(\mathcal E-T)\ge\tfrac12 S-2n^2.$$
At a maximum $x_*$ of $H$, this yields $S(x_*)\le4n^2$ and hence $H(x_*)\le6n^2$, implying that 
$$S=|\partial w|^2_{\omega_t}\le6n^2\,\,\,\,\, on \,\,\,\,\,X.$$
Integration along a minimizing geodesic gives
$$|w(x)-w(y)|\le \sqrt{12}n\cdot d_{\omega_t}(x,y), \,\,\,\forall x,y\in X,\,\,\forall t\in(0,1].$$

Thanks to \cite{FGS}, there is a uniform diameter upper bound $D$, depending only on $(X,\omega)$, for $(X,\omega_t)$; moreover, Ricci curvature of $\omega_t$ has uniform lower bound $-1$. Then using Bishop-Gromov relative volume comparison theorem gives a positive number $c$, depending on $n,\,D$, satisfying
$$
 \frac{Vol_{\omega_t}(B_{\omega_t}(x,r))}{V(t)}
   \ge c r^{2n}, \,\,\,\forall x\in X,\,\,r\in(0,1], \,\,t\in(0,1].
$$
We now choose $x_t$ with $|w_t(x_t)|=M_t:=\|w_t\|_{L^\infty(X)}$. May assume $M_t>0$. Set $L:=\sqrt{12}n$ and then choose
$r_t:=M_t/(2L)\le n/(2L)<1$. For $y\in B_{\omega_t}(x_t,r_t)$, the Lipschitz
bound gives $|w_t(y)|\ge M_t-Lr_t=M_t/2$. Consequently
$$
 Ct\ge\int_X w_t^2\frac{\omega_t^n}{V(t)}
   \ge\frac{M_t^2}{4}\frac{Vol_{\omega_t}(B_t(x_t,r_t))}{V(t)}
   \ge\frac{c}{4(2L)^{2n}}M_t^{2n+2}.
$$
It follows that $M_t\le Ct^{\frac{1}{2n+2}}$. Recall that $\partial_t\log f_t=\frac{w_t}{t}$ by \eqref{eq-Delta-w}, then for any $0<s<t\le1$, integration at each fixed $x$ yields
$$
 \|\log f_t-\log f_s\|_{L^\infty(X)}
 \le\int_s^t\frac{\|w_\tau\|_{L^\infty(X)}}{\tau}d\tau
 \le C\int_s^t\tau^{\frac{1}{2n+2}-1}d\tau
 =C(2n+2)\left(t^{\tfrac{1}{2n+2}}-s^{\tfrac{1}{2n+2}}\right).
$$
Comparing with $f_1$ gives $\|\log f_t\|_\infty\le
\|\log f_1\|_\infty+C(2n+2)=:K<\infty$, since $f_1$ is smooth and positive, which immediately implies a uniform positive lower bound for $f_t$ and hence finishes the proof of Lemma \ref{prop-f-lower}.
We remark that the same estimate actually yields a stronger conclusion that $\log f_t$ is a Cauchy sequence in $C^0(X)$. Therefore, $\log f_t$, and hence $f_t$, uniformly converges to a unique limit in $C^0(X)$, as $t\to0^+$.
\end{proof}

We are now ready to prove the existence and regularity of an $L^1$ limit of $A=A(t)$.
\begin{prop}\label{prop-A-conv}
There exist a time sequence $t_\ell\to0^+$ and a smooth $g$-orthogonal parallel rank-$(n-\nu)$ projection $P$ on $T^{1,0}X$ such that $A(t_\ell)\to P$ in $L^1(X,\frac{\omega^n}{V_\omega})$, and $Q_g(P)=0$ everywhere on $X$.
\end{prop}
\begin{proof}
Firstly, combining Lemma \ref{lem-nabla-bd}, \ref{lem-int-conv} and \ref{prop-f-lower} gives a decay estimate 
\begin{equation}\label{eq-nabla-decay}
\int_X|\nabla^gA|_g\frac{\omega^n}{V_\omega}=\int_X|\nabla^gA|_gf_t^{-1}\frac{\omega_t^n}{V(t)}\le C_1\int_X|\nabla^gA|_g\frac{\omega_t^n}{V(t)}\le C\sqrt t.
\end{equation}
This bound and Lemma \ref{lem-L1} together provide a uniform $W^{1,1}$ bound for $A_t$, $t\in(0,1]$, with respect to the fixed metric $\omega$.

Applying the tensor version of Rellich-Kondrachov compactness theorem for sections of
$\mathcal V=\operatorname{End}(T^{1,0}X)$ that the inclusion
$W^{1,1}(X,\mathcal V)\hookrightarrow L^1(X,\mathcal V)$ is compact (see e.g. \cite[Theorem 10.2.36(c)]{Nic})
gives a time subsequence $t_\ell\to0$ and a $P\in L^1(X,\mathcal V)$ such that 
$$
 \int_X|A_{t_\ell}-P|_g\frac{\omega^n}{V_\omega}\longrightarrow0,\qquad
 \int_X|\nabla^g A_{t_\ell}|_{g}\frac{\omega^n}{V_\omega}\le C\sqrt{t_\ell}\longrightarrow0.
$$
The second part implies $\nabla^h P=0$ in the sense of distributions. For completeness we present some details. Let $\Phi$ be a smooth endomorphism-valued one-form on $X$ and let
$(\nabla^g)^*$ be the formal adjoint with respect to $g$ and $\frac{\omega^n}{V_\omega}$. Both $\Phi$ and $(\nabla^g)^*\Phi$ are bounded on $X$. Using the convergence
of $A_{t_\ell}$, we see
$$
 \int_X(P,(\nabla^g)^*\Phi)_g\frac{\omega^n}{V_\omega}
  =\lim_{\ell\to\infty}\int_X(A_{t_\ell},(\nabla^g)^*\Phi)_g\frac{\omega^n}{V_\omega}
  =\lim_{\ell\to\infty}\int_X(\nabla^g A_{t_\ell},\Phi)_g\frac{\omega^n}{V_\omega}=0,
$$
proving $\nabla^g P=0$
in the sense of distributions. Further, since
$A_{t_\ell}\to P$ almost everywhere on $X$ and $|A_{t_\ell}|_g\le n$ on $X$, we know $|P|_g\le n$ almost everywhere on $X$.
To see smoothness of $P$, let $L=(\nabla^g)^*\nabla^g$ on $\mathcal V=End(T^{1,0}X)$, which is an elliptic operator with smooth coefficients such that
$LP=0$ in the sense of distributions. Then by the elliptic Weyl lemma (see e.g. \cite[Corollary 10.3.10]{Nic}), we may assume the limit $P$ is smooth. Therefore, $P$ is a smooth complex-linear endomorphism of $T^{1,0}X$, and it is $g$-parallel (i.e. $\nabla^gP=0$), semi-positive definite Hermitian  everywhere on $X$ and satisfies $|P|_g\le n$ on $X$ and $P^{*_g}=P$ (as $A_t^{*_g}=A_t$ for any $t$), i.e. $P$ is $g$-orthogonal.

We now check that $P$ is a rank-$(n-\nu)$ projection, i.e. for any $x\in X$, $P_x^2=P_x$ and $dim\, Im P_x=n-\nu$. Firstly observe that $e_k(P_x)$ is independent in $x$. Actually, for any $x,y\in X$ and a piecewise
smooth path $c$ from $x$ to $y$, write $U_s$ for the $g$-parallel
transport from $x$ to $c(s)$, and take $u\in T_x^{1,0}X$. Combining $g$-parallelness of $P$ and uniqueness of parallel transport yields
$P_{c(s)}U_su=U_sP_xu$. In particular, $P_y=U_1P_xU_1^{-1}$, and hence for every number $\theta$,
$$
 \det(I+\theta P_y)=\det(I+\theta P_x).
$$
Equality of the coefficients of $\theta^k$ gives $e_k(P_y)=e_k(P_x)$. Set $c_k:=e_k(P_x)$ for this constant.

Since both $|A_t|_g,\,|P|_g\le n$ on $X$, we know $e_k(\cdot)$ on these endomorphisms is a function of uniformly bounded Lipschitz constant, and thus
 \begin{align}
 \left|\int_Xe_k(A_{t_\ell})\frac{\omega_{t_\ell}^n}{V(t_\ell)}-c_k\right|
 &\le\int_X |e_k(A_{t_\ell})-e_k(P)|\frac{\omega_{t_\ell}^n}{V(t_\ell)}\nonumber\\
 &\le C\int_X|A_{t_\ell}-P|_{h}\frac{\omega^n}{V_\omega}\longrightarrow0.\nonumber
 \end{align}
Comparing with the first part of Lemma \ref{lem-int-conv} gives $c_k=\binom{n-\nu}{k}$. Consequently $\det(I+\theta P)=(1+\theta)^{n-\nu}$ pointwise and, equivalently,  
$\det(\lambda I-P)=\lambda^{\nu}(\lambda-1)^{n-\nu}$, from which we conclude that $P$ has  eigenvalues $1$ of multiplicity $n-\nu$ and $0$ of multiplicity $\nu$. It is therefore the orthogonal projection onto its
rank-$(n-\nu)$ image, which is preseved by $g$-parallel transport. Moreover, since $\nabla^{0,1}P=\bar\partial P=0$, the
matrix of $P$ in holomorphic coordinates is holomorphic.

Finally, we check that $Q_g(P)=0$ everywhere on $X$. Firstly note that, when acting on uniformly bounded endomorphisms, $Q_g(\cdot)$ also has a uniformly bounded Lipschitz constant. Then we see

 \begin{align}
 0\le-\int_XQ_g(P)\frac{\omega^n}{V_\omega}
 &\le \int_X|Q_g(A_{t_\ell})-Q_g(P)|\frac{\omega^n}{V_\omega}-\int_XQ_g(A_{t_\ell})\frac{\omega^n}{V_\omega}\\
 &\le C\int_X|A_{t_\ell}-P|_g\frac{\omega^n}{V_\omega}-C\int_XQ_g(A_{t_\ell})\frac{\omega_t^n}{V(t)}\longrightarrow0 .
 \end{align}
implying $\int_XQ_g(P)\frac{\omega^n}{V_\omega}=0$ and hence $Q_g(P)=0$ everywhere on $X$.

Proposition \ref{prop-A-conv} is proved.
\end{proof}

\section{Universal cover and splitting theorems}\label{sect-split}
Basing Proposition \ref{prop-A-conv}, in this section we shall study the universal cover of $(X,\omega)$.

\begin{prop}\label{prop-derham}
Let $P$ be the endomorphism constructed in  Proposition \ref{prop-A-conv}, $E:=Im\,P$, $F:=Im\,(I-P)$, and $(\tilde X,\tilde\omega)$ is the universal cover of $(X,\omega)$ with covering map $\pi:\tilde X\to X$.
\begin{itemize}
\item[(1)] $E$ and $F$ are $g$-parallel holomorphic subbundle of $T^{1,0}(X)$ and there is a holomorphic and $g$-orthogonal decomposition $T^{1,0}X=E\oplus F$. 
\item[(2)] $E$ equipped with the induced connection is flat.
\item[(3)] There is a holomorphic isometry 
\begin{equation}\label{eq-split}
\Psi:(\mathbb C^{n-\nu},\omega_E)\times(Y,\omega_Y)\to(\tilde X,\tilde\omega)
\end{equation}
with $d\Psi(T^{1,0}\mathbb C^{n-\nu}\oplus0)=\pi^*E$, $d\Psi(0\oplus T^{1,0}Y)=\pi^*F$ and $(Y,\omega_Y)$ is a simply-connected complete K\"{a}hler manifold of nonpositive holomorphic sectional curvature.
\item[(4)] There exist two closed semipositive forms $\theta$ and $\omega_{\perp}$ on $X$, with 
$$\omega=\theta+\omega_{\perp} \,\,\,on\,\,\,X,\,\,\,\,\,\,\,\Psi^*\pi^*\theta=\omega_E\,\,\,and\,\,\,\Psi^*\pi^*\omega_{\perp}=\omega_Y\,\,\,on\,\,\,\mathbb C^{n-\nu}\times Y.$$
\end{itemize}
\end{prop}

\begin{proof}
Item (1) immediately follows from the properties of $P$ in Proposition \ref{prop-A-conv}. For item (2), since $E$ is $g$-parallel, for each $u\in E_x$ we have $R^{E}(u,\bar u,u,\bar u)=R^g(u,\bar u,u,\bar u)$, and the latter is zero by $Q_g(P)=0$ and $u$ is an eigenvector of $P_x$ with eigenvalue $1$. Using symmetry of the curvature operator we conclude $R^E(u_1,\bar{u}_2,u_3,\bar u_4)=0$ for any $u_1,u_2,u_3,u_4\in E_x$, proving item (2). Item (3) is a direct application of K\"{a}hler version of de Rham splitting theorem and uniformization theorem in flat case \cite[Section IX.7-8]{KN-II}. To see item (4), we naturally define $\theta(u,\bar v):=\omega(Pu,\bar v)$ and $\omega_{\perp}(u,\bar v):=\omega((I-P)u,\bar v)$ for $(1,0)$-vectors $u,v$. Using $g$-parallelness of $\omega$ and $P$ we easily see that $\theta$ and $\omega_\perp$ are also $g$-parallel and hence $d$-closed; while using positivity of $\omega$, we see that $\theta$ and $\omega_\perp$ are semipositive. Actually, $\theta$ is positive on $E$ and vanishes on $F$, while $\omega_\perp$ is positive on $F$ and vanishes on $E$. The three identities can be directly checked by their definitions.
\end{proof}

\begin{rem}
A key difference from the case of nonpositive bisectional curvature studied in \cite{WuZh,Liu} is that the quasi-nagativity of Ricci curvature of the factor $(Y,\omega_Y)$ in the above splitting remains unclear (except in $\nu=1$ case), which prevents us from directly applying Wu-Zheng theory (see Theorem \ref{thm-wz-1}).
\end{rem}

A key step is to show that the metrics $\omega_t$ also split under the above splitting structure of $(\tilde X,\tilde\omega)$, and then further prove that their metric factor on $Y$ will eventually have strictly negative Ricci curvature.

\begin{prop}\label{prop-split-omega-t}
Under the splitting \eqref{eq-split}, set $\rho:=\pi\circ\Psi:M:=\mathbb C^{n-\nu}\times Y\to X$. We have
$$\rho^*\omega_t=t\omega_E\oplus\eta_t,$$
where $\eta_t$ is a smooth family of K\"{a}hler metrics on $Y$ satisfying $Ric(\eta_t)=-\eta_t+t\omega_Y$.
\end{prop}
\begin{proof}
Fix $t>0$. Write $p_1,p_2$ for the
factor projections of $M$. Set
$$
 \Omega:=\rho^*\omega=p_1^*\omega_E+p_2^*\omega_Y,\qquad
 \Phi:=\varphi_t\circ\rho,\qquad \tilde\Omega=\rho^*\omega_t,\qquad \chi:=t\Omega-Ric(\Omega).
$$
Pullback gives $\tilde\Omega=\chi+\dd \Phi>0$ and $\tilde\Omega^n=e^\Phi \Omega^n$.

For every $a\in\mathbb C^{n-\nu}$, let $T_a(w,y)=(w+a,y),\,(w,y)\in\mathbb C^{n-\nu}\times Y$. Each $T_a$ is a holomorphic isometry of $\Omega$ and hence preserves $\chi$. Define $v_a=\Phi\circ T_a-\Phi$, and $\tilde\Omega_a=T_a^*\tilde\Omega\). Pulling back
the lifted equation by $T_a$ and dividing by $\tilde\Omega^n=e^\Phi \Omega^n$ gives
\begin{align}\label{eq-Omega-comp}
                 \tilde\Omega_a=\tilde\Omega+\dd v_a>0,\qquad
                 \frac{\tilde\Omega_a^n}{\tilde\Omega^n}=e^{v_a}.
\end{align}

Let $\Gamma$ be the deck group of $\rho$. Each $\gamma\in\Gamma$
is an $\Omega$-isometry and preserves the splitting. Therefore, 
$$
 \gamma(w,y)=(A_\gamma w+b_\gamma,\sigma_\gamma(y)),\qquad
 A_\gamma\in U(n-\nu),\qquad \gamma T_a=T_{A_\gamma a}\gamma .
$$
Here $\sigma_\gamma$ is a holomorphic $\omega_Y$-isometry.
Since $\rho\circ\gamma=\rho$, we have $\Phi\circ\gamma=\Phi$.

Fix $r>0$ and set $S_r=\{a\in\mathbb C^{n-\nu}:|a|_{\omega_E}=r\}$.
Set $D(x,a)=v_a(x)$, the commutation law gives
$$
 D(\gamma x,A_\gamma a)
 =\Phi(T_{A_\gamma a}\gamma x)-\Phi(\gamma x)
 =\Phi(\gamma T_a x)-\Phi(x)=D(x,a).
$$

Since $X$ is compact, we may fix a compact set $K\subset M$ meeting every deck orbit (i.e. $\rho(K)=X$).
For every $(x,a)\in M\times S_r$, choose $\gamma$ with $\gamma x\in K$.
Since $A_\gamma$ is unitary, $(\gamma x,A_\gamma a)\in K\times S_r$
and has the same value of $D$. Thus $D$ takes exactly the same values
on $M\times S_r$ as on $K\times S_r$. The map $(x,a)\mapsto T_a x$
is smooth, so $D$ is continuous. Compactness of $K\times S_r$ gives
two pairs $(x_0,a_0),(x_1,a_1)$ in this set with

 \begin{align}
 \sup_{M\times S_r}D&=\max_{K\times S_r}D=v_{a_0}(x_0),\\
 \inf_{M\times S_r}D&=\min_{K\times S_r}D=v_{a_1}(x_1).
 \end{align}

In particular, $v_{a_1}(x_1)\le v_a(x)\le v_{a_0}(x_0)$ for every
$x\in M$ and $a\in S_r$. Taking $a=a_0$ in the upper bound and
$a=a_1$ in the lower bound shows that $v_{a_0}$ has a global maximum at $x_0$ and $v_{a_1}$ has a global minimum at $x_1$ on all of $M$. Applying the maximum principle with \eqref{eq-Omega-comp} gives $v_{a_1}(x_1)\ge0$ and $v_{a_0}(x_0)\le0$, and hence $v_a(x)=0$ for every $x\in M$
and every $|a|=r$. Since $r>0$ is arbitrary and $T_0$ is the
identity, $\Phi\circ T_a=\Phi$ for every $a\in\mathbb C^{n-\nu}$.

Taking $a=-w$ at $(w,y)$ gives
$\Phi(w,y)=\Phi(0,y)=:\widehat \phi_t(y)$, which is smooth in $y\in Y$ and satisfies
$\dd\Phi=p_2^*\dd\widehat \phi_t)$.

Using the splitting of $\Omega=p_1^*\omega_E+p_2^*\omega_Y$, we know $Ric(\Omega)=p_2^*Ric(\omega_Y)$ and   hence $\tilde\Omega=p_1^*(t\omega_E)+p_2^*(t\omega_Y-Ric(\omega_Y)+\dd\widehat \phi_t)$. Set $\eta_t:=t\omega_Y-Ric(\omega_Y))+\dd\widehat \phi_t$, which is a family of K\"{a}hler metrics on $Y$ satisfying
 \begin{align}
 \tilde\Omega=p_1^*(t\omega_E)+p_2^*\eta_t,\qquad
 e^{\widehat \phi_t}=t^{n-\nu}\,\frac{\eta_t^\nu}{\omega_Y^\nu},
             \qquad Ric(\eta_t)=-\eta_t+t\omega_Y.
 \end{align}
Proposition \ref{prop-split-omega-t} is proved.
\end{proof}

We record a useful consequence from the above proof for later discussion.

\begin{rem}\label{rem-sigma-preserve}
For every $\gamma\in\Gamma$, the transverse biholomorphism
$\sigma_\gamma:N\to N$ preserves $\omega_Y$. Further, using definitions of $\widehat \phi_t$ and $\eta_t$, one sees that $\sigma_\gamma$ also preserves $\eta_t$ for $t>0$.
\end{rem}

We now prove a key observation that $Ric(\eta_t)$ is uniformly negative on $Y$ for sufficiently small $t$.
\begin{prop}\label{prop-eta-ricci}
Let the setup and notations be the same as Proposition \ref{prop-split-omega-t}. There is a small positive number $t_0\in(0,1]$ such that for any $t\in(0,t_0]$,
$$Ric(\eta_t)\le-\frac12\eta_t\qquad on \qquad Y.$$
\end{prop}
\begin{proof}
Recall that $\eta_t$ satisfies $Ric(\eta_t)=-\eta_t+t\omega_Y$ on $Y$, then it suffices to prove that $tr_{\eta_t}\omega_Y$ is uniformly bounded on $Y\times(0,1]$. Moreover, since $\rho:\mathbb C^{n-\nu}\times Y\to X$ is surjective and locally biholomorphic and 
$$(tr_{\eta_t}\omega_Y)(y)=(\rho^*tr_{\omega_t}\omega_\perp)(w,y)=(tr_{\omega_t}\omega_\perp)(\rho(w,y)),\,\,\forall (w,y)\in\mathbb C^{n-\nu}\times Y,$$ 
it is enough to unifromly bound $tr_{\omega_t}\omega_\perp$ on $X\times(0,1]$, here $\omega_\perp$ is the semipositive $(1,1)$-form on $X$ defined in Proposition \ref{prop-derham} (4), which satisfies $\rho^*\omega_\perp=p_2^*\omega_Y$. To bound $tr_{\omega_t}\omega_\perp$, we first observe that by applying Wu-Yau's Schwarz lemma \cite{WY16,TY} to $\eta_t$ and $\omega_Y$ on $Y$, we have
$$\Delta_{\eta_t}\log tr_{\eta_t}\omega_Y\ge-1+\frac{t}{\nu}tr_{\eta_t}\omega_Y,$$
pulling which back by $p_2$ gives
$$\Delta_{\tilde\Omega}\log tr_{\tilde\Omega}(p_2^*\omega_Y)\ge-1+\frac{t}{\nu}tr_{\tilde\Omega}(p_2^*\omega_Y).$$
Recall that $\tilde\Omega=\rho^*\omega_t$ and use again that $\rho$ is surjective and locally biholomorphic, we conclude
\begin{equation}
\Delta_{\omega_t}\log tr_{\omega_t}\omega_\perp\ge-1+\frac t\nu tr_{\omega_t}\omega_\perp\ge-1.
\end{equation}
We can apply Lemma \ref{lem-est} (4) to conclude
$$\log tr_{\omega_t}\omega_\perp\le C+\int_X\log tr_{\omega_t}\omega_\perp\frac{\omega_t^n}{V(t)}$$
and hence, by Jensen's inequality,
\begin{equation}\label{eq-tr-bd}
tr_{\omega_t}\omega_\perp\le e^Ce^{\int_X\log tr_{\omega_t}\omega_\perp\frac{\omega_t^n}{V(t)}}\le e^C\int_Xtr_{\omega_t}\omega_\perp\frac{\omega_t^n}{V(t)}.
\end{equation}
To bound the last integral, observe that by using the splitting again we have $tr_{\omega_t}\omega=\frac{n-\nu}{t}+tr_{\omega_t}\omega_\perp$ and hence 
$$\int_Xtr_{\omega_t}\omega_\perp\frac{\omega_t^n}{V(t)}=\int_Xtr_{\omega_t}\omega\frac{\omega_t^n}{V(t)}-\tfrac{n-\nu}{t}=\frac{n\int_X\omega\wedge\omega_t^{n-1}}{V(t)}-\tfrac{n-\nu}{t}=\frac{V'(t)}{V(t)}-\tfrac{n-\nu}{t}=\frac{b'(t)}{b(t)}\le C,$$
where $b(t)$ is the polynomial defined in Lemma \ref{lem-est} (1) with $b(0)>0$. Substituting the last inequality into \eqref{eq-tr-bd}, we have a uniform bound for $tr_{\omega_t}\omega_\perp$, and hence the proof of Proposition \ref{prop-eta-ricci} is finished.
\end{proof}

\begin{rem}
We mention two direct applications of the above proposition. 
\begin{itemize}
\item[(1)] After pulling back by $\rho$, there holds
$$\rho^*Ric(\omega_t)=-\rho^*\omega_t+t\rho^*\omega=-\eta_t+t\omega_Y\le-\eta_t+Ct\eta_t\le-\frac12\eta_t\le0$$
on $\mathbb C^{n-\nu}\times Y$. Therefore, $Ric(\omega_t)\le0$ on $X$ when $t$ is sufficiently small. This answers \cite[Question 1.3]{DT} affirmatively before we establish semi-ampleness of $K_X$, namely, if a compact K\"ahler manifold admits a K\"ahler metric $\omega'$ with nonpositive holomorphic sectional curvature, then it also admits a K\"ahler metric $\omega''$ with nonpositive Ricci curvature.
\item[(2)] For a fixed sufficiently small $t$, $\eta_t$ automatically has uniformly bounded curvature on $Y$; actually we have $\sup_Y|Rm(\eta_t)|_{\eta_t}=\sup_X|Rm(\omega_t)|_{\omega_t}$, as can be checked by using the splitting of the universal cover of $(X,\omega_t)$. Since moreover $Ric(\eta_t)\le-\tfrac12\eta_t$, there exists a complete K\"ahler-Einstein metric $\eta_{KE}$ on $Y$ with $Ric(\eta_{KE})=-\eta_{KE}$ and uniformly bounded curvature \cite{Ch,LZ}, which is unique by Yau's classical work \cite{Yau}. By uniqueness we know $\eta_{KE}$ is invariant under each $\sigma_\gamma$, the $Y$-factor of $\gamma\in\Gamma$. Therefore, $\omega_E\oplus\eta_{KE}$ is invariant under deck group of $\mathbb C^{n-\nu}\times Y\to X$ and descends to a K\"ahler metric $\omega_{can}$ on $X$, which may be regarded as a canonical metric on $X$ as it has universal cover $(\mathbb C^{n-\nu},\omega_E)\times(Y,\eta_{KE})$. This extends a result of Liu \cite[Corollary 4]{Liu} in nonpositive bisectional curvature case to nonpositive holomorphic sectional curvature case.
\end{itemize}

\end{rem}

\section{Wu-Zheng theory and Proof of Theorem \ref{thm-main}}\label{sect-proof}
In this section, basing on the properties of universal cover proved above, we will prove our main Theorem \ref{thm-main} by using Wu-Zheng theory developed in \cite{WuZh}, which we reproduce as follows.
\begin{thm}[Wu-Zheng \cite{WuZh}]\label{thm-wz-1}
Let $(X,\chi)$ be a compact connected K\"ahler manifold. Assume its universal cover $(\tilde X,\tilde\chi)$ is holomorphically isometric to
$$(\mathbb C^{n-\nu},\omega_E)\times(Y^\nu,\chi_Y),\,\,\,\,\,1\le \nu\le n-1$$
Let $\Gamma$ be the deck group. Then every deck transformation $\gamma\in\Gamma$ has the form
$$
   \gamma(w,y)=(A_\gamma w+b_\gamma,\sigma_\gamma y),\qquad
   A_\gamma\in U(n-\nu),\qquad b_\gamma\in\mathbb C^{n-\nu},\qquad\sigma_\gamma\in Isom_{hol}(Y,\chi_Y).
$$
Set $\Gamma_1=p_1(\Gamma)$ and $\Gamma_2=p_2(\Gamma)$ be the projected groups to two factors, which are subgroups of $Isom_{hol}(\mathbb C^{n-\nu},\omega_E)$ and $Isom_{hol}(Y,\chi_Y)$, respectively. \\
(1) If $\chi_Y$ has \emph{quasi-negative Ricci curvature}, 

then the projected group $\Gamma_2$ is discrete in $Isom(Y,\chi_Y)$. \\

(2) If $\Gamma_2$ is discrete in $Isom(Y,\chi_Y)$, then 
\begin{itemize}
\item[(2.1)] $\Gamma_2$ is also closed in $Isom(Y,\chi_Y)$ and hence acts properly discontinuously on $Y$, and there exists a finite-index subgroup $\Gamma'\subset\Gamma$ such that $\Gamma_1':=p_1(\Gamma')$ consists of translations and $\Gamma_2':=p_2(\Gamma')$ acts freely on $Y$.
\item[(2.2)] Set $Z:=(\mathbb C^{n-\nu}\times Y)/\Gamma'$ and $B:=Y/\Gamma'_2$, with quotient maps $\pi_Z:\mathbb C^{n-\nu}\times Y\to Z$ and $\pi_Y:Y\to B$. Then $Z$ is a finite unramified cover of $X$ and the natural map
$$f:Z\to B, \pi_Z(w,y)\mapsto\pi_Y(y)$$
is a holomorphic torus bundle, and a metric fiber bundle with respect to the induced metrics on $Z$ and $B$.
\item[(2.3)] $K_Z=f^*K_B$.
\end{itemize}
\end{thm}
\begin{proof}
(1) The discreteness assertion in item (1) identically follows by the argument of Wu-Zheng \cite[Proof of Claim 1 in Theorem E]{WuZh}. Firstly note that the real analyticity of metric and nonpositive bisectional curvature in \cite{WuZh} are used to produce the splitting structure. After the spliting theorem being established, the proof of discreteness in \cite[Claim 1 in Theorem E]{WuZh} can be carried out under the quasi-negative Ricci curvature condition on $\chi_Y$. Actually, there are just two steps in \cite[Proof of Claim 1 in Theorem E]{WuZh} involving curvature condition: one is in applying Nadel's theorem in \cite[page 280, the last two paragraphs]{WuZh} and the another one is in applying Bochner technique to derive a contradiction in \cite[page 281, the last two paragraphs]{WuZh}. As can be directly checked without any modification, both of these two steps can be identically carried out by just assuming $\chi_Y$ has quasi-negative Ricci curvature. Note that this version of Wu-Zheng theorem has been also applied in Liu's work \cite[page 1604-1605]{Liu}.

(2) Given the discreteness of $\Gamma_2$, the conclusion in item (2.1) is exactly \cite[Claim 2 in Theorem E]{WuZh}. Note that this step does not involve any curvature condition and Wu-Zheng's argument in \cite[Claim 2 in Theorem E]{WuZh} applies without any modification. The conclusion in item (2.2) is an immediate consequence of item (2.1). Here we just check the last formula for canonical line bundles in item (2.3). To see this, we recall that $Z$ has the universal cover $\mathbb C^{n-\nu}\times Y$ and each deck transformation acts diagonally, and the projected group to the first factor $\Gamma_1'$ contains translations only. As a result, the $(1,0)$-form frame $dz^1,\,...,\,dz^{n-\nu}$ on $\mathbb C^{n-\nu}$ descends to global nowhere-vanishing holomorphic $(1,0)$-forms $\lambda^1$, ..., $\lambda^{n-\nu}$ on $Z$. Locally over a small open neighborhood $U\subset B$, we know $f^{-1}(U)=T\times U$ holomorphically, where $T$ is a fixed complex $(n-\nu)$-dimensional torus with holomorphic cotangent bundle trivialized by $\lambda^1,...,\lambda^{n-\nu}$, and if $\beta$ is a local frame of $K_B$, then 
$$\lambda^1\wedge\cdots\wedge\lambda^{n-m}\wedge f^*\beta$$
is a local frame of $K_Z$ over $f^{-1}(U)$, which transforms exactly as $\beta$ up to the pullback of $f$. Therefore, we conclude $K_Z=f^*K_B.$
\end{proof}

Following up Wu-Zheng's theorem above, let's record one more useful observation for later use.
\begin{lem}\label{lem-semiample}
Assume the same setup and notations in Theorem \ref{thm-wz-1}. If the Ricci curvature of $\chi_Y$ is negative on $Y$, then $K_B$ is ample, $K_Z$ and $K_X$ are semi-ample and $f:Z\to B$ is the semi-ample fibration of $Z$.
\end{lem}
\begin{proof}
We use the same notations in Theorem \ref{thm-wz-1}. Since $\Gamma_2'\subset \Gamma_2\subset Isom_{hol}(Y,\chi_Y)$, $\chi_Y$ descends to a smooth K\"ahler metric $\chi_B$ on $B$ with $\pi_Y^*\chi_B=\chi_Y$. In particular, $\chi_B$ has negative Ricci curvature, namely, $K_B$ is ample and hence, since $K_Z=f^*K_B$, $K_Z$ is semi-ample and $f:Z\to B$ is the semi-ample fibration of $Z$. Note that for the finite unramified cover $h:Z\to X$, we have $K_Z=h^*K_X$. Recall a classical theorem of Fujita \cite[Theorem (1.20)]{F} that a holomorphic line bundle on a compact complex manifold is semiample if its pullback under a surjective holomorphic map from a compact complex manifold is semiample. Applying this theorem to $h:Z\to X$ yields semi-ampleness of $K_X$.

Lemma \ref{lem-semiample} is proved.
\end{proof}

\subsection{Proof of Theorem \ref{thm-main}}\label{subsect-poof}
In our case, by Proposition \ref{prop-derham} the original K\"ahler manifold $(X,\omega)$ of nonpositive holomorphic sectional curvature has the universal cover $(\mathbb C^{n-\nu},\omega_E)\times(Y^\nu,\omega_Y)$; however, the quasi-negativity of Ricci curvature of the non-Euclidean factor $(Y,\omega_Y)$ is unclear, which is a key difference from the case of nonpositive bisectional curvature studied in \cite{WuZh,Liu}. To overcome this difficulty, we shall instead use $\omega_t$ as an auxiliary metric to apply Wu-Zheng's Theorem \ref{thm-wz-1}, whose properties are prerared in Propositions \ref{prop-split-omega-t} and \ref{prop-eta-ricci}.
\begin{proof}[Proof of Theorem \ref{thm-main}]
Item (1) is proved in Proposition \ref{prop-derham} (3). Next we prove items (2) and (3). To begin with, we first mention that the universal cover of $(X,\omega_t)$ is $(\mathbb C^{n-\nu},t\omega_E)\times(Y^\nu,\eta_t)$ by Proposition \ref{prop-split-omega-t}, and $\eta_t$ has negative Ricci curvature for sufficiently small $t$ by Proposition \ref{prop-eta-ricci}. To apply Theorem \ref{thm-wz-1}, fix a sufficiently small $t$ with $Ric(\eta_t)<0$ on $Y$, and then consider $\chi:=\tfrac1t\omega_t$. Then $(X,\chi)$ has the universal cover 
$$\rho:(\mathbb C^{n-\nu},\omega_E)\times (Y,\chi_Y)\to(X,\chi),\qquad \chi_Y:=\tfrac1t\eta_t,\qquad Ric(\chi_Y)<0\,\,\,on\,\,\,Y.$$
Since Ricci curvature of $\chi_Y$ is negative everywhere on $Y$, we can directly apply Theorem \ref{thm-wz-1} and Lemma \ref{lem-semiample} to conclude items (2) and (3). Here for item (2) we mention that since the universal covers of $(X,\omega)$ and $(X,\chi)$ split with respect to the same cover map $\rho:\mathbb C^{n-\nu}\times Y\to X$, which have the same deck group and projected groups, the metric $\omega_E\oplus\omega_Y=\rho^*\omega$ and $\omega_Y$ also respectively descend to $Z$ and $B$, with respect to which $f:Z\to B$ is also a metric fiber bundle.

Theorem \ref{thm-main} is proved. 
\end{proof}

\appendix

\section{A compact K\"ahler surface of negative holomorphic sectional curvature but non-definite Ricci curvature}\label{app-ex}
In this appendix we shall exhibit a compact K\"ahler surface, whose holomorphic sectional curvature is negative everywhere but Ricci curvature is NOT nonpositive somewhere, answering a question in \cite[Remark 2.10]{Di}.\\

Let $C_1$ and $C_2$ be two closed Riemann surfaces of genus at least two, and $X:=C_1\times C_2$, which is a compact K\"ahler surface of ample canonical line bundle.
\begin{exmp}\label{ex-curv}
Arbitrarily fix a point $p\in X$. There is a K\"ahler metric $\omega$ on $X$ satisfying
\begin{itemize}
\item[(1)] $\omega$ has negative holomoirphic sectional curvature everywhere on $X$;
\item[(2)] At $p$, $Ric(\omega)$ has eigenvalues of opposite signs;

\end{itemize}
\end{exmp}
\begin{proof}[Proof of Example \ref{ex-curv}]
Let $\omega_{C_1}$ and $\omega_{C_2}$ be hyperbolic metrics on $C_1$ and $C_2$ respectively, normalized to have holomorphic sectional curvature $-1$. Set $\omega_0=\pi_1^*\omega_{C_1}+\pi_2^*\omega_{C_2}$ be the product metric, where $\pi_j$ are the projections. According to uniformization theorem, locally in a product disc holomorphic coordinate $(z,w)$ centered at $p=(p_1,p_2)$,
$$\omega_0(z,w)=\sqrt{-1}\left(h(z)dz\wedge d\bar z+h(w)dw\wedge d\bar w\right), \,\,\,\,where\,\,\,\,h(\xi)=\frac{1}{(1-\tfrac{|\xi|^2}{2})^2},$$
where for convenience we have applied a rescaling to make the chosen coordinate an $\omega_0$-normal coordinate. In a product $\omega_0$-unitary frame $\{e_1,e_2\}$, where $e_i$ is tangent to $C_i$, for $V=ue^1+ve^2$ of $\omega_0$-length one the holomorphic sectional curvature satisfies
$$H_{\omega_0}(V)=-|u|^4-|v|^4\le\tfrac12(|u|^2+|v|^2)^2=-\tfrac12,$$

We now modify $\omega_0$ in its K\"ahler class. Choose $0<r<R$ so that the closed ball of radius $R$ lies in the above-chosen
product chart. Take a smooth nonincreasing function $\tau$ on
$[0,\infty)$ valued in $[0,1]$, equal to $1$ on $[0,r^2]$ and
zero on $[R^2,\infty)$, and then set
\begin{equation}\label{hat}
 F:=\tau(|z|^2+|w|^2)|zw|^2,\qquad
 \hat\omega:=\omega_0-\delta\,\dd F,
\end{equation}
where we regard $F\in C^{\infty}(X,\mathbb R)$ by naturally extending $F$ by zero. We may fix a sufficiently small $\delta\in(0,\tfrac12)$ such that $\hat\omega$ is a K\"ahler metric on $X$ with  
\begin{equation}\label{eq-h-hatomega}H_{\hat\omega}(V)\le-\frac14, \,\,\,\forall x\in X\,\,\,\forall V\in T^{1,0}_xX.
\end{equation}
Locally near the center $p$, $F(z,w)=|zw|^2$, and hence the matrix $\hat g$ of $\hat\omega$ is
$$\hat g=g_0-\delta\begin{pmatrix}|w|^2&\bar z w\\ z\bar w&|z|^2\end{pmatrix},$$
where $g_0$ is the matrix of $\omega_0$. At the center $p$, $\hat g=I_2$ and all its first derivatives vanish, namely, the above-chosen local chart is also an $\hat\omega$-normal holomorphic chart; in particular, with $(z^1,z^2)=(z,w)$, by direct computations we have 
\begin{align}\label{eq-entries-hat}
 R^{\hat\omega}_{1\bar1 1\bar1}=R^{\hat\omega}_{2\bar2 2\bar2}=-1,\qquad
 R^{\hat\omega}_{1\bar1 2\bar2}=R^{\hat\omega}_{2\bar2 1\bar1}=R^{\hat\omega}_{1\bar2 2\bar1}=R^{\hat\omega}_{2\bar1 1\bar2}=\delta,\,\,\,at\,\,\,p.
\end{align}
We mention that $\hat\omega$ already has positive bisectional curvature at $p$ on pair $\{\partial_z,\partial_w\}$ but still has negative Ricci curvature everywhere (for sufficiently small $\delta$). To construct a K\"ahler metric of positive Ricci curvature on some directions, we need a further modification on the metric.

On $C_1$ we use the same $\tau$ as above to define
$$
 A(z):=\int_0^{|z|^2}\tau(t)\,dt,\qquad
 \eta:=e^{-A}\omega_{C_1}.
$$
Extend $A$ by its constant value outside the chosen disc. It is easy to see that $\eta$
is a K\"ahler metric on $C_1$, whose matrix $k:=e^{-A}h$ satisfies
\begin{equation}\label{eta}
-(\log k)_{z\bar z}(z)=-h(z)+\tau(|z|^2)+|z|^2\tau'(|z|^2)\le 1-h(z)=\frac{(1-\tfrac{|z|^2}{2})^2-1}{(1-\tfrac{|z|^2}{2})^2}
\end{equation}
in the chosen disc. Therefore, the (Gauss) curvature $K_\eta$ of $\eta$ is negative everywhere on $X$ except at $p$, where $K_\eta(p)=0$. Also, for later discussion we mention that, by definition of $h$ and $A(z)=|z|^2$ near the center $p_1$, direct computations give
\begin{equation}\label{eq-k-der}
 k(0)=1,\qquad \frac{\partial k}{\partial z}(0)=0,\qquad \frac{\partial ^2k}{\partial z\partial \bar z}(0)=0.
\end{equation}

We now define, for $s>0$,
\begin{equation}\label{sum}
 \Omega_s:=\widehat\omega+s\pi_1^*\eta,\qquad \pi_1:X\longrightarrow C_1.
\end{equation}
Obviously, for any $s\ge0$, $\Omega_s$ is a K\"ahler metric on $X$. We observe that for any $s>0$, any $q\in X$ and $V\in T_q^{1,0}X$, 
\begin{equation}\label{eq-mon}
R^{\Omega_s}(V,\bar V,V,\bar V)\le R^{\hat\omega}(V,\bar V,V,\bar V).
\end{equation}
To check this we consider the holomorphic embedding
$$
 J:(X,\Omega_s)\longrightarrow
 (X\times C_1,\hat\omega\oplus s\eta),\qquad
 J(q)=(q,\pi_1(q)),$$
which is isometric since $J^*(\hat\omega\oplus s\eta)=\hat\omega+s\pi_1^*\eta=\Omega_s$.
Write $W=d\pi_1(V)$, so $dJ(V)=(V,W)$. Applying Kobayashi's classical theorem that
holomorphic sectional curvature decreases under restriction to a complex submanifold \cite[Theorem 9.1]{Ko} gives
$$
 H^{\Omega_s}(V)\le H^{\hat\omega\oplus s\eta}(dF(V)).
$$
Since $|V|_{\Omega_s}^4=|(V,W)|_{\hat\omega\oplus s\eta}^4$, multiplying by this common value and using the product curvature formula gives
 \begin{align}
 R^{\Omega_s}(V,\bar V,V,\bar V)
 &\le R^{\hat\omega\oplus s\eta}(dJ(V),\overline{dJ(V)},dJ(V),\overline{dJ(V)})\nonumber\\
 &=R^{\hat\omega}(V,\bar V,V,\bar V)+sK_\eta(\pi_1(q))|W|_{\eta}^4\nonumber\\
 &\le R^{\hat\omega}(V,\bar V,V,\bar V),\nonumber
 \end{align}
proving \eqref{eq-mon}. 

Since, by \eqref{eq-h-hatomega}, $R^{\hat\omega}(V,\bar V,V,\bar V)<0$ for any nonzero $V$, we see that $R^{\Omega_s}(V,\bar V,V,\bar V)<0$ for any nonzero $V$. Therefore, the holomorphic sectional curtvature of $\Omega_s$ is negative everywhere.

Finally, let's compute the Ricci curvature of $\Omega_s$ at $p$. By the construction, near $p$ the matrix of $\Omega_s$ is given by
$$
G_s=\hat g+\begin{pmatrix}sk(z)&0\\ 0&0\end{pmatrix}.
$$
In particular, combining with \eqref{eq-k-der}, we immediately conclude
$$
G_s(p)=\begin{pmatrix}1+s&0\\ 0&1\end{pmatrix}\,\,\,\,and\,\,\,\,R^{\Omega_s}_{i\bar jk\bar l}(p)=R^{\hat\omega}_{i\bar jk\bar l}(p),\,\,\forall i,j,k,l=1,2.
$$
Recall that $R^{\hat\omega}_{i\bar jk\bar l}(p)$ is given in \eqref{eq-entries-hat} and $Ric(\Omega_s)_{i\bar j}(p)=\tfrac{1}{1+s}R^{\Omega_s}_{i\bar j1\bar 1}(p)+R^{\Omega_s}_{i\bar j2\bar 2}(p)$, we arrive at
$$Ric(\Omega_s)(p)=\begin{pmatrix}\delta-\tfrac{1}{1+s}&0\\ 0&-1+\tfrac{\delta}{1+s}\end{pmatrix},$$
which is NOT semi-negative for any $s>\tfrac1\delta-1$. 

We also mention that $R^{\Omega_s}_{1\bar 12\bar 2}(p)=R^{\hat\omega}_{1\bar 12\bar 2}(p)=\delta$, namely, $\Omega_s$ has positive bisectional curvature at $p$ on (orthogonal) pair $\{\partial_z,\partial_w\}$.

Example \ref{ex-curv} is proved.
\end{proof}

\begin{exmp}\label{ex-curv-1}
For any $2\le\nu\le n$, there exists an $n$-dimensional compact K\"ahler manifold of nef canonical line bundle and numerical dimension $\nu$, whose holomorphic sectional curvature is nonpositive everywhere but Ricci curvature is not nonpositive somewhere. For example, let $(X,\omega)$ be the compact K\"ahler surface in Example \ref{ex-curv} and $Z:=(T^{n-\nu},\omega_T)\times(X,\omega)\times (M^{\nu-2},\omega_M)$, where $(T^{n-\nu},\omega_T)$ is an $(n-\nu)$-dimensional flat complex torus and $(M,\omega_M)$ is a $(\nu-2)$-dimensional compact K\"ahler manifold of negative holomorphic sectional curvature (e.g. product of $(\nu-2)$ closed Riemann surfaces of genus at least two). Then $Z$ with the product metric satisfies all the requirements.
\end{exmp}

\section*{AI Disclosure}
LLMs are used as auxiliary tools to check some of the mathematical computations and arguments. The author takes full responsibility for the content of this paper, which is independently written and verified by the author and contains no AI-generated content.

\end{document}